\documentclass[12pt,reqno]{amsart}
\usepackage[a4paper,margin=2.5cm]{geometry}
\usepackage{amsmath,amsthm,amssymb,mathrsfs}
\usepackage{bbm}
\newcommand{\bbm}[1]{\mathbbm{#1}}
\usepackage{cite}
\usepackage{xcolor}
\usepackage[normalem]{ulem}
\usepackage[colorlinks=true]{hyperref}
\hypersetup{
  linkcolor=blue,
  citecolor=green!40!black,
  urlcolor=red
}

\newtheorem{theorem}{Theorem}[section]

\newtheorem{lemma}[theorem]{Lemma}
\newtheorem{corollary}[theorem]{Corollary}

\newtheorem*{example*}{Example}
\newtheorem{proposition}[theorem]{Proposition}
\newtheorem*{proposition*}{Proposition}

\numberwithin{equation}{section}

\newcommand{\one}{\bbm{1}}
\newcommand{\Q}{\mathbb Q}
\newcommand{\N}{\mathbb N}
\newcommand{\Z}{\mathbb Z}
\newcommand{\C}{\mathbb C}
\newcommand{\R}{\mathbb R}
\newcommand{\T}{\mathbb T}

\newcommand{\m}{\mathfrak m}

\title{Pointwise ergodic theorems for balanced words}

\author{Tongjin LI}
\address{School of Mathematics and Statistics \& Hubei Key Laboratory of Mathematical Sciences, Central China Normal University, Wuhan, 430079, China}
\email{tongjin.li@mails.ccnu.edu.cn}

\begin{document}
\raggedbottom\setlength{\emergencystretch}{3em}

\begin{abstract}
\emergencystretch=3em

Let $w=w_1w_2\cdots \in \{0,1\}^{\N}$ be an infinite binary word.
We call $w$ \emph{$L^p$-good} ($1\le p\le\infty$)
if the averages
$
 N^{-1}\sum_{n=1}^N  f\bigl(T_{w_n} \cdots T_{w_1} x\bigr)
$
converge almost everywhere for every pair of commuting
measure-preserving transformations $T_0,T_1$ on any probability
space $(X,\mu)$ and every $f\in L^p(X,\mu)$.
We characterize $L^1$-goodness of $C$-balanced binary words
in terms of finitely many weights determined by
$s_n\bmod (2C+1)$,
where $s_n=\sum_{j=1}^n w_j$. 
For every ergodic shift-invariant probability measure on the
space of $C$-balanced binary words, almost every word is
$L^1$-good.
We further prove that every one-sided fixed word of a primitive
binary substitution is $L^1$-good whenever the second eigenvalue
of its incidence matrix has modulus less than one.
Examples include the Fibonacci and Thue--Morse words.
\end{abstract}


\maketitle
\begingroup
\setlength{\parskip}{0pt}
\tableofcontents
\endgroup
\newpage

\section{Introduction}

A sequence $\mathbf u=(u_n)_{n\ge1}$ in $\N_0^2$ will be called a \emph{lattice path},
or simply a \emph{path}.
Write $u_n=(a_n,b_n)$.
Fix $1\le p\le\infty$. We call $\mathbf u$ an \emph{$L^p$-good path}
if, for every probability space $(X,\mu)$,
every pair of commuting measure-preserving transformations
$T_0,T_1$ of $X$, and every $f\in L^p(X,\mu)$, the averages
\[
 A_N^{\mathbf u}f(x)
 =\frac1N\sum_{n=1}^N
 f(T_0^{a_n}T_1^{b_n}x)
\]
converge for $\mu$-almost every $x$.

Which paths in $\N_0^2$ are $L^p$-good?
For $u_n=(an,bn)$ with $a,b\in\N_0$, Birkhoff's ergodic theorem
applied to $T_0^aT_1^b$ 
shows that $\mathbf u$ is $L^1$-good.
Bourgain~\cite{Bourgain1988} obtained pointwise $L^2$ convergence
along polynomial paths for commuting transformations.
The polynomial mapping theorem of Mirek and Trojan~\cite[Theorem~A]{MirekTrojan2016}
extends Bourgain's result. Let $P_0,P_1$ be
integer-valued polynomials with $P_0(0)=P_1(0)=0$. For commuting invertible
 measure-preserving transformations $T_0,T_1$, the averages
\[
 \frac1N\sum_{n=1}^N f\bigl(T_0^{P_0(n)}T_1^{P_1(n)}x\bigr)
\]
converge almost everywhere for every $f\in L^p(X)$, $1<p<\infty$.
For $\Z^2$-actions, Liu, Liu and Yu~\cite[Theorem~3.2]{LiuLiuYu2026}
proved pointwise $L^1$ convergence of averages over all lattice points
in a strip of fixed width and irrational slope. 

We study paths that stay within bounded distance of a ray.
Here the path
specifies which lattice points to visit and in what order.
For each $1\le p\le\infty$, Theorem~\ref{thm:path-residue-weights}
characterizes the $L^p$-good paths in this class in terms of
finitely many weighted averages of a single transformation.
We apply it to paths that start at the origin and move
one unit to the right or upwards at each step. Record a right step by $0$ and an upward step by $1$.
The resulting binary word $w=w_1w_2\cdots$ specifies the entire path.
Put $s_0(w)=0$ and $s_n(w)=\sum_{j=1}^n w_j$ for $n\ge1$.
We write $s_n$ when the word is fixed. After $n$ steps the
path is at $(n-s_n,s_n)$, and the averages are
\begin{equation}\label{averaging-along-word}
 A_N^w f(x) =\frac1N\sum_{n=1}^N  f\bigl(T_{w_n} \cdots T_{w_1} x\bigr)=\frac1N\sum_{n=1}^N f\bigl(T_0^{\,n-s_n}T_1^{\,s_n}x\bigr).
\end{equation}
We call $w$ an \emph{$L^p$-good word} if its associated
path $(n-s_n,s_n)_{n\ge1}$ is $L^p$-good.

The random ergodic theorem of Ulam and
von Neumann~\cite{UlamVonNeumann1945} concerns words whose letters are
sampled independently with a common distribution. For each fixed pair
$T_0,T_1$ and each fixed $f\in L^1(X)$, the averages $A_N^w f$ converge
$\mu$-almost everywhere for almost every sampled word $w$.
For $w$ to be $L^1$-good, the same word must work for every
probability space, every commuting pair and every $f\in L^1(X)$.
The order of these quantifiers matters even for the two circle maps
$T_0x=2x\bmod 1$ and $T_1x=3x\bmod 1$ 
 on $\T=\R/\Z$ with normalized Lebesgue measure $\m$. If both letters have positive
probability, then for almost every sampled word $w$ there exists a
function $f_w\in L^\infty(\T)$ for which $A_N^w f_w$ diverges on a set
of positive Lebesgue measure~\cite[Theorem~1.6]{FanFanLiLinfty2026}.

For a positive integer $C$, a binary word $w$ is \emph{$C$-balanced}
if the numbers of ones in any two factors of $w$ of the same length
differ by at most $C$. We call $w$ \emph{balanced} if it is
$C$-balanced for some $C$.
The path of a $C$-balanced word stays within bounded distance of a ray.
Indeed, the frequency $\alpha=\lim_{n\to\infty}s_n/n$
exists and $|s_n-n\alpha|\le C$ for all $n$ 
\cite[proof of Proposition~7]{Adamczewski2003}. On
the circle group,
balance suffices for pointwise $L^1$ convergence when $T_0$ and
$T_1$ are multiplication by two coprime integers at least two
\cite[Proposition~6.1]{FanFanLiLp2026}. Lacey, Petersen, Wierdl and Rudolph proved that all Sturmian
words and, more generally, all words in a certain class of rotation
codings are $L^1$-good~\cite[Theorem~3]{LPWR1994}.

 Already among
$2$-balanced words, however, one can arrange the steps so that
the frequency of visits to one point in a two-point system fails to
converge. We give the example in Section~\ref{sec:residue}.

For a general path $(a_n,b_n)_{n \ge 1}$ in $\N_0^2$, put $k_n=a_n+b_n$.
For the ray in direction $(1-\alpha,\alpha)$, where $\alpha\in[0,1]$, the vertical discrepancy
$b_n-\alpha k_n$ determines the horizontal discrepancy
$a_n-(1-\alpha)k_n=-(b_n-\alpha k_n)$.
Our criterion tests the residues of $b_n$ by weighted averages of
a single transformation at the times $k_n$. If $|b_n-\alpha k_n|\le D$ for an integer $D\ge0$, the residue of
$b_n$ modulo $2D+1$ determines $b_n$ uniquely, since no two distinct
integers in $[\alpha k_n-D,\alpha k_n+D]$ have the same residue.

\begin{theorem}\label{thm:path-residue-weights}
Fix $1\le p\le\infty$. Let $\mathbf u=(u_n)_{n\ge1}$ be a path in
$\N_0^2$, with $u_n=(a_n,b_n)$, and put $k_n=a_n+b_n$. Suppose that
for some $\alpha\in[0,1]$ and some
integer $D\ge0$,
\[
 |b_n-\alpha k_n|\le D\qquad(n\ge1).
\]
Set $M=2D+1$. The following are equivalent.
\begin{enumerate}
\renewcommand{\labelenumi}{\textup{(\roman{enumi})}}
\item The path $\mathbf u$ is $L^p$-good.
\item For any probability-preserving system $(Y,\nu,R)$
and any $g\in L^p(Y)$, the averages
\begin{equation}\label{eq:path-residue-averages}
 \frac1N\sum_{n=1}^N \one_{\{r\}}(b_n\bmod M)\,g(R^{k_n}y),\qquad r\in\Z/M\Z,
\end{equation}
converge for $\nu$-almost every $y$.
\end{enumerate}%

\end{theorem}

We prove Theorem~\ref{thm:path-residue-weights} in
Section~\ref{sec:residue}. For a word path, $k_n=n$. We record the case $p=1$.

A sequence $u:\N\to\C$ is a \emph{universal pointwise $L^p$ good weight}
if, for every measure-preserving transformation $R$ of a probability space
$(Y,\nu)$ and every $g\in L^p(Y)$, the averages
$N^{-1}\sum_{n=1}^N u(n)g(R^ny)$ converge for $\nu$-almost every $y$.

\begin{corollary}\label{thm:balanced-word-residue-weights}
 Let $w$ be a $C$-balanced binary word and set $M=2C+1$.
Then $w$ is $L^1$-good if and only if the $M$ residue indicators
\begin{equation}\label{eq:word-residue-indicators}
 \bigl(\one_{\{r\}}(s_n\bmod M)\bigr)_{n\ge1},\qquad r\in\Z/M\Z,
\end{equation}
are universal pointwise $L^1$ good weights.
\end{corollary}

We first apply the criterion when the word is sampled from an ergodic
shift-invariant measure. In this setting the residue indicators record
returns in a finite extension of the shift, so the return-times theorem
of Bourgain, Furstenberg, Katznelson and Ornstein~\cite{BFKO1989}
gives the following consequence.

\begin{theorem}\label{cor:balanced-subshift-universal-pet}
Fix a positive integer $C$. Let $\nu$ be an ergodic shift-invariant
probability measure on a one-sided binary subshift $X$.
If $\nu$-almost every word is $C$-balanced, then there is a set
$W\subseteq X$ with $\nu(W)=1$ such that every $w\in W$ is $L^1$-good.
\end{theorem}

The set $W$ is common to all target systems and all $L^1$ functions.
Section~\ref{subsec:returns-to-balanced-words} gives the proof.
Conversely, the case $C=2$ already implies the
return-times theorem for indicator functions (Proposition~\ref{prop:balanced-return-times}).

Corollary~\ref{cor:balanced-word-orbit-closure} applies this result
to orbit closures. Proposition~\ref{thm:balanced-skew-product-limit}
identifies the limit when the skew product is ergodic.

What can we say about a prescribed fixed word of a primitive substitution?
A substitution $\sigma$ on $\{0,1\}$ assigns a nonempty finite word
to each letter and extends to infinite words by concatenation.
A one-sided word $w$ is fixed by $\sigma$ if $\sigma(w)=w$.
The substitution is primitive if, for some $k\ge1$, both $\sigma^k(0)$ and
$\sigma^k(1)$ contain both letters. The column indexed by $a$ in its
incidence matrix records the numbers of zeros and ones in $\sigma(a)$.

\begin{theorem}\label{thm:primitive-binary-substitution-pet}
Let $\sigma$ be a primitive binary substitution whose incidence matrix
has Perron--Frobenius eigenvalue $\lambda$ and second eigenvalue $\theta$.
If $|\theta|<1$, then every one-sided fixed word of $\sigma$ is $L^1$-good.
\end{theorem}

Examples include the Fibonacci and Thue--Morse words. 
The conclusion can fail when $\theta=1$ (Section~\ref{subsec:substitution-boundary}). For Thue--Morse,
Fan, Fan, Queff\'elec and Queff\'elec previously obtained convergence
to the Haar integral for every $L^1$ function when the two transformations are commuting epimorphisms of a compact abelian
group whose product is ergodic~\cite[Proposition~3.10]{FFQQ2026}.
Our conclusion of almost-everywhere convergence allows arbitrary
commuting measure-preserving transformations.

Adamczewski's theorem already
gives balance under this eigenvalue condition~\cite[Theorem~13(i)]{Adamczewski2003}.
In Section~\ref{subsec:substitution-proof}, we verify the residue
criterion for each fixed word. When
$0<|\theta|<1$, we use the pure discrete spectrum of the two-sided shift
and continuous representatives of its eigenfunctions to show that the residue
indicators are Weyl almost periodic.
 When $\theta=0$,
we show that the prefix counts 
modulo $2C+1$ form a uniformly recurrent
automatic sequence, where $C$ is a balance constant for $w$.
Appendix~\ref{sec:background} explains how the spectral results
apply to a prescribed fixed word and how the decomposition of an
automatic sequence leads to weighted convergence.

\section[A residue criterion for lattice paths]
{A residue criterion for lattice paths}\label{sec:residue}

\begin{proof}[Proof of Theorem~\ref{thm:path-residue-weights}]
For $r\in\Z/M\Z$, put $v_r(n)=\one_{\{r\}}(b_n\bmod M)$.

\textup{(i)} implies \textup{(ii)}.
Suppose that 
$\mathbf u$ is $L^p$-good.
Given $(Y,\nu,R)$ and $g\in L^p(Y)$, equip $Y\times(\Z/M\Z)$ with the product of $\nu$ and
uniform measure. The commuting measure-preserving maps
\[
 T_0(y,j)=(Ry,j),\qquad T_1(y,j)=(Ry,j+1)
\]
satisfy $T_0^{a_n}T_1^{b_n}(y,0)=(R^{k_n}y,b_n\bmod M)$.
For the function $(y,j)\mapsto g(y)\one_{\{r\}}(j)$, the path
average starting at $(y,0)$ is precisely the average in
\eqref{eq:path-residue-averages}.
Since $\{0\}$ has measure $1/M$ under the uniform measure, almost-everywhere convergence
on the product gives convergence for $\nu$-almost every $y$ on this fibre.

\textup{(ii)} implies \textup{(i)}.
Assume the convergence in \eqref{eq:path-residue-averages}. 
Fix commuting measure-preserving transformations
$T_0,T_1$ of a probability space $(X,\mu)$ and a function $f\in L^p(X)$.
We will realize a reference path in the direction $(1-\alpha,\alpha)$.
 On $X\times(\R/M\Z)$, with normalized
Lebesgue measure on the second factor, set
\[
 S(x,t)=\bigl(T_{\lfloor t+\alpha\rfloor-\lfloor t\rfloor}x,\,
                 (t+\alpha)\bmod M\bigr),\qquad 0\le t<M.
\]
The floor increment is either zero or one. Each $T_i$ preserves $\mu$,
and the circle rotation preserves Lebesgue measure, so $S$ preserves
the product measure. For $0\le t<1$, put
$c_n=\lfloor t+k_n\alpha\rfloor$ and $t_n=(t+k_n\alpha)\bmod M$.
Adding an integer multiple of $M$ to the phase leaves each floor
increment unchanged. The sum of the first $k_n$ increments thus
telescopes to $c_n$. By commutativity,
\begin{equation}\label{eq:reference-path-iterate}
 S^{k_n}(x,t)=(T_0^{\,k_n-c_n}T_1^{\,c_n}x,t_n),
 \qquad \lfloor t_n\rfloor\equiv c_n\pmod M.
\end{equation}

The bound $|c_n-k_n\alpha|<1$ and the hypothesis
$|b_n-k_n\alpha|\le D$ give $|b_n-c_n|<D+1$. This integer displacement
therefore lies in $[-D,D]$. For $r\in\Z/M\Z$ and $0\le s<M$, let $d_r(s)$
be the unique integer in $[-D,D]$ congruent to $r-\lfloor s\rfloor$
modulo $M=2D+1$, and set
\[
 F_r(x,s)=f\bigl(T_0^{D-d_r(s)}T_1^{D+d_r(s)}x\bigr).
\]
The exponents are nonnegative. For each $s$, the map acting on $x$
preserves $\mu$, so $F_r$ has the same $L^p$ norm as $f$, also for
$p=\infty$. When $r=b_n\bmod M$, the congruence in \eqref{eq:reference-path-iterate}
gives $d_r(t_n)=b_n-c_n$. The resulting exponents in $F_r(S^{k_n}(x,t))$
are
\[
 (k_n-c_n)+D-(b_n-c_n)=a_n+D,\qquad
 c_n+D+(b_n-c_n)=b_n+D .
\]
Since $v_r(n)$ selects precisely this residue, we obtain
\begin{equation}\label{eq:path-average-decomposition}
 A_N^{\mathbf u}f(T_0^DT_1^Dx)
 =\sum_{r\in \Z/M\Z}\frac1N\sum_{n=1}^N v_r(n)F_r(S^{k_n}(x,t))
 \qquad(0\le t<1).
\end{equation}
Apply \eqref{eq:path-residue-averages} with $R=S$ and $g=F_r$
for each of the finitely many $r$. The right-hand side of
\eqref{eq:path-average-decomposition} converges almost everywhere
on the product. On $X\times[0,1)$ the left-hand side is
independent of $t$, and $[0,1)$ has measure $1/M$ on the circle.
Fubini's theorem gives convergence for $\mu$-almost every $x$.
Since $T_0^DT_1^D$ preserves $\mu$, the same holds for $A_N^{\mathbf u}f(x)$.
This proves that $\mathbf u$ is $L^p$-good.
\end{proof}

\begin{proof}[Proof of Corollary \ref{thm:balanced-word-residue-weights}]
For the word averages in \eqref{averaging-along-word}, the path is
$u_n=(n-s_n,s_n)$, so $b_n=s_n$ and $k_n=n$.
If $\alpha$ is the frequency of ones in $w$,
then $C$-balance gives $|s_n-n\alpha|\le C$ for every $n$.
Apply Theorem~\ref{thm:path-residue-weights} with $p=1$ and $D=C$.
With $M=2C+1$ and $k_n=n$, the averages in
\eqref{eq:path-residue-averages} become
\[
 \frac1N\sum_{n=1}^N \one_{\{r\}}(s_n\bmod M)\,g(R^ny),
 \qquad r\in\Z/M\Z .
\]
Thus condition~\textup{(ii)} of Theorem~\ref{thm:path-residue-weights}
is precisely the good-weight condition for the $M$ indicators
in \eqref{eq:word-residue-indicators}.

\end{proof}

The following example 
gives a $2$-balanced word that is not
$L^p$-good for any $1\le p\le\infty$.
\begin{example*}
Concatenate the blocks $0110$ and $1001$ so that the proportion $p_K$
of $0110$ among the first $K$ blocks has no limit.
For example, write $A=0110$ and $B=1001$, and take
\[
 w=A\,B^2\,A^4\,B^8\,A^{16}\,B^{32}\cdots ,
\]
where the exponent gives the number of consecutive copies of a block.
It is clear that $w$ is $2$-balanced.
For $j\ge1$, the first $2j$ runs contain $4^j-1$ blocks, of which
$1+4+\cdots+4^{j-1}=(4^j-1)/3$ are copies of $A$.
The next run adds $4^j$ copies of $A$. Hence
\[
 p_{4^j-1}=\frac13,\qquad
 p_{2\cdot4^j-1}=\frac{(4^j-1)/3+4^j}{2\cdot4^j-1}
 \longrightarrow\frac23 .
\]
On $\Z/2\Z$ with uniform measure take $T_0s=s$ and $T_1s=s+1$.
Starting at $0$, the orbit visits $0$ three times during a block $0110$
and once during a block $1001$. Both blocks end at $0$, so
\[
\bigl(A_{4K}^w\one_{\{0\}}\bigr)(0)
 =\frac1{4K}\sum_{n=1}^{4K}\one_{\{0\}}(s_n\bmod 2)
 =\frac{3p_K+(1-p_K)}4
 =\frac14+\frac12 p_K.
\]
Along $K=4^j-1$ and $K=2\cdot4^j-1$, these averages tend to
$5/12$ and $7/12$, respectively.
The average diverges at a point of measure $1/2$.

\end{example*}

\section{Pointwise ergodic theorems for almost every balanced word}
\label{sec:almost-sure}

\subsection{From return times to balanced words}
\label{subsec:returns-to-balanced-words}

The return-times theorem of Bourgain, Furstenberg, Katznelson and
Ornstein~\cite[p.~42]{BFKO1989} states that if $T$ is an ergodic
measure-preserving transformation of a probability space and $B$ is
a measurable set of positive measure, then for almost every $z$ the
sequence $\bigl(\one_B(T^nz)\bigr)_{n\ge1}$ is a universal
pointwise $L^1$ good weight.

We apply this theorem to the set $X\times\{0\}$ in a finite extension of
the shift. Varying the initial point in the fibre over a word $w$
gives all the residue indicators required by
Corollary~\ref{thm:balanced-word-residue-weights}.

\begin{proof}[Proof of Theorem~\ref{cor:balanced-subshift-universal-pet}]
Set $M=2C+1$.
By Corollary~\ref{thm:balanced-word-residue-weights}, it suffices to
show that for $\nu$-almost every word $w$, each of the $M$ residue
indicators in \eqref{eq:word-residue-indicators} is a universal
pointwise $L^1$ good weight.

\smallskip
\noindent\emph{Step 1. Realize all residue indicators as visits to one set.}
Let $\sigma$ be the left shift and equip $X\times\Z/M\Z$ with
$\widehat\nu=\nu\times m_M$, where $m_M$ is normalized counting measure.
The transformation
\begin{equation}\label{eq:residue-extension}
 \widehat\sigma(w,j)=(\sigma w,j+w_1\bmod M)
\end{equation}
preserves $\widehat\nu$, since $\sigma$ preserves $\nu$ and addition
by $w_1$ permutes the fibre. Take $B=X\times\{0\}$. After $n$ steps
the second coordinate is $j+s_n\bmod M$. Thus, starting at $j=-r$,
we have
\begin{equation}\label{eq:residues-as-visits}
 \one_{\{r\}}(s_n\bmod M)= \one_B\bigl(\widehat\sigma^{\,n}(w,-r)\bigr).
\end{equation}

\smallskip
\noindent\emph{Step 2. Apply the return-times theorem to $B$.}
The extension \(\widehat\sigma\)  need not be ergodic.
We first show that the extension has at most $M$ ergodic components.
Let $E$ be a measurable
invariant set and write $E_w=\{j\in\Z/M\Z:(w,j)\in E\}$ for its
fibre over $w$. Since $\widehat\sigma^{-1}E=E$ up to a null set and
each fibre has only $M$ points, for $\nu$-almost every $w$ we have
\[
 j\in E_w\quad\Longleftrightarrow\quad j+w_1\in E_{\sigma w}
 \qquad\text{for every }j\in\Z/M\Z .
\]
Thus $E_{\sigma w}=E_w+w_1$ for $\nu$-almost every $w$.
By ergodicity of $\nu$, the shift-invariant function $w\mapsto\#E_w$
equals a constant $k\in\{0,\ldots,M\}$ almost everywhere. Hence
\[
 \begin{aligned}
 \widehat\nu(E)
 &=\int_X\left(\frac1M\sum_{j\in\Z/M\Z}\one_E(w,j)\right)d\nu(w)
 \\
 &=\int_X\frac{\#E_w}{M}\,d\nu(w)
=\frac{k}{M}.
 \end{aligned}
\]

Every invariant set of positive measure therefore has measure at
least $1/M$. Choose a partition, modulo null sets, into as many
invariant sets of positive measure as possible. There are at most
$M$ such sets. For each piece $E_i$, the transformation
$\widehat\sigma$ is ergodic with respect to the invariant probability
measure $\widehat\nu_i(H)=\widehat\nu(H\cap E_i)/\widehat\nu(E_i)$,
since otherwise $E_i$ could be split into two invariant sets of
positive measure.

Fix a component $E_i$. If $\widehat\nu_i(B)>0$, the return-times
theorem applied to $B$ in $(X\times\Z/M\Z,\widehat\nu_i,\widehat\sigma)$
gives a set $G^{(i)}\subseteq E_i$ of full $\widehat\nu_i$-measure
such that, for every $z\in G^{(i)}$, every measure-preserving target
system $(Y,\eta,R)$ and every $g\in L^1(Y,\eta)$, the averages
\[
 \frac1N\sum_{n=1}^N \one_B(\widehat\sigma^{\,n}z)\,g(R^ny)
\]
converge for $\eta$-almost every $y$.

If $\widehat\nu_i(B)=0$, then $\widehat\nu_i(\widehat\sigma^{-n}B)=0$
for every $n\ge1$. Removing these preimages from $E_i$ gives a set
$G^{(i)}$ of full component measure on which all the weights vanish.
Taking $G=\bigcup_i G^{(i)}$ gives $\widehat\nu(G)=1$ and the asserted
convergence for every $z\in G$.

\smallskip
\noindent\emph{Step 3. Apply the residue criterion to almost every word.}
We first choose a set of words for which Step~2 applies to every
initial residue $j$. For $j\in\Z/M\Z$, let $G_j=\{w\in X:(w,j)\in G\}$.
Since $\widehat\nu$ is the product of $\nu$ and normalized counting measure, 
we have
\[
 0=\widehat\nu(G^c)=\frac1M\sum_{j\in\Z/M\Z}\nu(X\setminus G_j).
\]
Since every summand is nonnegative, $\nu(G_j)=1$ for each $j$.
Let $W$ consist of the $C$-balanced words in $\bigcap_{j\in\Z/M\Z}G_j$.
There are only $M$ sets in this intersection, and $\nu$-almost every
word is $C$-balanced by hypothesis. Thus $\nu(W)=1$, and for each
$w\in W$ we have $(w,j)\in G$ for every $j\in\Z/M\Z$.

For every $w\in W$ and every residue $r$, we have $(w,-r)\in G$.
By \eqref{eq:residues-as-visits}, the weight in Step~2 for $z=(w,-r)$
is precisely $\bigl(\one_{\{r\}}(s_n\bmod M)\bigr)_{n\ge1}$.
Thus each residue indicator is a universal pointwise $L^1$ good weight.
Since $w$ is $C$-balanced,
Corollary~\ref{thm:balanced-word-residue-weights} 
shows that $w$ is $L^1$-good.
\end{proof}

\subsection{From \texorpdfstring{$2$}{2}-balanced words to return times}
\label{subsec:balanced-words-to-returns}

The case $C=2$ suffices to recover the return-times theorem for
indicator functions. We encode the values $1$ and $0$ of an indicator
along an orbit by the blocks $10$ and $01$, respectively. A cyclic
coordinate of order three then allows us to recover the weighted
averages from the path averages.

\begin{proposition}[Return times for indicators]\label{prop:balanced-return-times}
The following assertions are equivalent.
\begin{enumerate}
\item[\textup{(i)}] For every ergodic probability-preserving system
$(\Omega,\mu,T)$ and every measurable set $B\subseteq\Omega$ with
$\mu(B)>0$, the sequence $\bigl(\one_B(T^nx)\bigr)_{n\ge1}$ is a
universal pointwise $L^1$ good weight for $\mu$-almost every $x$.

\item[\textup{(ii)}] For every positive integer $C$ and every
shift-invariant ergodic probability measure $\nu$ on a one-sided
binary subshift $X$, if $\nu$-almost every word is $C$-balanced,
then there is a set $W\subseteq X$ of full $\nu$-measure such that
every $w\in W$ is $L^1$-good.

\item[\textup{(iii)}] Assertion~\textup{(ii)} holds for $C=2$.
\end{enumerate}
\end{proposition}

\begin{proof}
The proof of
Theorem~\ref{cor:balanced-subshift-universal-pet}
gives \textup{(i)}$\Rightarrow$\textup{(ii)}. Taking $C=2$ gives
\textup{(ii)}$\Rightarrow$\textup{(iii)}. It remains to prove
\textup{(iii)}$\Rightarrow$\textup{(i)}.
Let $(\Omega,\mu,T)$ be an ergodic probability-preserving system
and let $B\subseteq\Omega$ be measurable with $\mu(B)>0$.

\smallskip
\noindent\emph{Step 1. Encode visits by pairs of letters.}
For $x\in\Omega$ form a word $w(x)$ by concatenating the blocks
\begin{equation}\label{eq:return-pair-coding}
 (w_{2k-1}(x),w_{2k}(x))=
 \begin{cases}
  (1,0),&T^kx\in B,\\
  (0,1),&T^kx\notin B,
 \end{cases}
 \qquad k\ge1.
\end{equation}
Clearly $w(x)$ and all its shifts are $2$-balanced.

\smallskip
\noindent\emph{Step 2. Construct an ergodic tower of height two.}
Since $\sigma^2w(x)=w(Tx)$ and $T$ preserves $\mu$,
the pushforward of $\mu$ under the map $x\mapsto w(x)$
is invariant under $\sigma^2$, but need not be invariant
under $\sigma$.
Let $m_2$ be the uniform probability measure on $\{0,1\}$.
On $(\Omega\times\{0,1\},\mu\times m_2)$ define
\[
 U(x,0)=(x,1),\qquad U(x,1)=(Tx,0).
\]
The two levels correspond to the two letters of a pair.
In particular, $U^2(x,0)=(Tx,0)$.

For a measurable set $E\subseteq\Omega\times\{0,1\}$, write
$E_j=\{x:(x,j)\in E\}$. Then
\[
 U^{-1}E=(E_1\times\{0\})\cup(T^{-1}E_0\times\{1\}).
\]
Since $\mu(T^{-1}E_0)=\mu(E_0)$, we obtain
\[
 (\mu\times m_2)(U^{-1}E)
 =\tfrac12\mu(E_1)+\tfrac12\mu(T^{-1}E_0)
 =(\mu\times m_2)(E).
\]

If $U^{-1}E=E$ modulo null sets, comparison of the two levels gives
$E_0=E_1=T^{-1}E_0$ modulo $\mu$-null sets.
Ergodicity of $T$
gives $(\mu\times m_2)(E)=\mu(E_0)=\mu(E_1)\in\{0,1\}$, so $U$ is ergodic.

\smallskip
\noindent\emph{Step 3. Realize the shift as a factor of the tower.}
Let $X=\{0,1\}^{\N}$ and define
\[
 \Phi:\Omega\times\{0,1\}\longrightarrow X,\qquad
 \Phi(x,j)=\sigma^j w(x).
\]
Each coordinate of $\Phi$ is measurable by the coding in \eqref{eq:return-pair-coding}.
The identity $w(Tx)=\sigma^2w(x)$ gives
\[
 \begin{aligned}
 \Phi(U(x,0))&=\sigma w(x)=\sigma\Phi(x,0),\\
 \Phi(U(x,1))&=w(Tx)=\sigma^2w(x)=\sigma\Phi(x,1).
 \end{aligned}
\]
Thus $\Phi\circ U=\sigma\circ\Phi$.
Let $\nu=\Phi_*(\mu\times m_2)$
be the pushforward of $\mu\times m_2$ under $\Phi$.
For every Borel set $A\subseteq X$,
\[
 \nu(\sigma^{-1}A)
 =(\mu\times m_2)(U^{-1}\Phi^{-1}A)
 =(\mu\times m_2)(\Phi^{-1}A)=\nu(A).
\]
If $A$ is $\sigma$-invariant modulo $\nu$-null sets, then
$\Phi^{-1}A$ is $U$-invariant modulo $(\mu\times m_2)$-null sets.
By Step~2, $\nu(A)\in\{0,1\}$. Hence $(X,\nu,\sigma)$ is ergodic.

By Step~1, both $w(x)$ and $\sigma w(x)$ are $2$-balanced for every
$x$, so $\nu$-almost every word is $2$-balanced.
By \textup{(iii)}, 
there is a set $W$ of full $\nu$-measure such that
every $w\in W$ is $L^1$-good.
Since each phase has probability $1/2$,
\[
 0=\nu(W^c)=\tfrac12\mu\{x:w(x)\notin W\}
             +\tfrac12\mu\{x:\sigma w(x)\notin W\}.
\]
Consequently, $\Omega_B=\{x\in\Omega:w(x)\in W\}$ has full
$\mu$-measure. This set is independent of the target system and
the target function.

\smallskip
\noindent\emph{Step 4. Recover the return-time averages.}
Fix $x\in\Omega_B$. Let $(Y,\eta,R)$ be any measure-preserving
probability system and let $g\in L^1(Y,\eta)$. On $Y\times\Z/3\Z$
with uniform measure on the second factor, define
\[
 T_0(y,j)=(y,j-1),\qquad T_1(y,j)=(Ry,j+1),
 \qquad F(y,j)=g(y)\one_{\{1\}}(j).
\]
The maps $T_0,T_1$ commute and preserve the product measure.
Each pair acts by $(y,j)\mapsto(Ry,j)$. For the orbit starting
at $(y,0)$, the two possible paths during the $k$th pair are
\[
 \begin{aligned}
  10\qquad &(R^{k-1}y,0)\xrightarrow{T_1}(R^ky,1)
                          \xrightarrow{T_0}(R^ky,0),\\
  01\qquad &(R^{k-1}y,0)\xrightarrow{T_0}(R^{k-1}y,-1)
                          \xrightarrow{T_1}(R^ky,0).
 \end{aligned}
\]
Since $1\ne-1$ in $\Z/3\Z$, only the first step of a $10$ pair
can contribute to the sum. By \eqref{eq:return-pair-coding}, the $k$th pair is $10$
exactly when $T^kx\in B$.
Thus
\begin{equation}\label{eq:recover-return-averages}
 2A_{2N}^{w(x)}F(y,0)
 =\frac1N\sum_{k=1}^N\one_B(T^kx)\,g(R^ky).
\end{equation}
The word $w(x)$ is $L^1$-good because it belongs to $W$.
Since $F\in L^1$, the path averages converge almost
everywhere on the product. The fibre at $0$ has measure $1/3$, so
the right-hand side of \eqref{eq:recover-return-averages} converges
for $\eta$-almost every $y$.
Since $(Y,\eta,R)$ and $g$ were arbitrary, the sequence
$\bigl(\one_B(T^kx)\bigr)_{k\ge1}$ is a universal pointwise $L^1$
good weight for every $x\in\Omega_B$. This proves \textup{(i)}.
\end{proof}

\subsection{Orbit closures of balanced words}
\label{subsec:balanced-orbit-closures}

The example in Section~\ref{sec:residue} shows that a $C$-balanced
word $w$ need not itself be $L^1$-good.

\begin{corollary}\label{cor:balanced-word-orbit-closure}
Let $w$ be a $C$-balanced binary word and let
\[
 X_w=\overline{\{\sigma^k w:k\ge0\}}\subseteq\{0,1\}^{\N}
\]
be its one-sided shift orbit closure. For every ergodic shift-invariant probability
measure $\nu$ on $X_w$, $\nu$-almost every $v\in X_w$ is $L^1$-good.
\end{corollary}

\begin{proof}
Fix $v\in X_w$ and two blocks of equal length occurring in $v$.
Choose a prefix of $v$ containing both occurrences. Since $v$ belongs
to the orbit closure of $w$, some shift of $w$ begins with this prefix.
Thus both blocks occur in $w$, so their numbers of ones differ by at
most $C$. Hence every word in $X_w$ is $C$-balanced.
Theorem~\ref{cor:balanced-subshift-universal-pet} now applies to
$(X_w,\nu,\sigma)$.
\end{proof}

\subsection{The limit for ergodic skew products}
\label{subsec:ergodic-skew-product-limit}

We now identify the limit when the skew product is ergodic.
As above, $\sigma$ denotes the left shift on $X$.

\begin{proposition}\label{thm:balanced-skew-product-limit}
The set $W$ in Theorem~\ref{cor:balanced-subshift-universal-pet}
can be chosen to have the following additional property.
 Let $T_0,T_1$ be commuting measure-preserving transformations
of a probability space $(Y,\mu)$. If the skew product
\[
 S(v,y)=(\sigma v,T_{v_1}y)
 \qquad\text{on }(X\times Y,\nu\times\mu)
\]
is ergodic, then for every $w\in W$ and every $f\in L^1(Y,\mu)$,
\[
 A_N^w f \longrightarrow \int_Y f\,d\mu
 \qquad\text{almost everywhere and in }L^1(Y,\mu).
\]
\end{proposition}

\begin{proof}
\noindent\emph{Step 1. Choose a common set of words.}
Let $W_0$ be the set of full $\nu$-measure given by
Theorem~\ref{cor:balanced-subshift-universal-pet}.
For each finite binary word $u$, let $[u]$ denote the cylinder
of words in $X$ beginning with $u$. Since $\nu$ is ergodic
and there are only countably many such cylinders, Birkhoff's
ergodic theorem gives a set $W_1\subseteq X$ of full
$\nu$-measure such that, for every $w\in W_1$ and every
finite binary word $u$,
\begin{equation}\label{eq:cylinder-frequencies}
 \lim_{N\to\infty}\frac1N\sum_{j=0}^{N-1}
 \one_{[u]}(\sigma^jw)=\nu([u]).
\end{equation}
Set $W=W_0\cap W_1$. Then $\nu(W)=1$, and $W$ is independent
of $(Y, \mu, T_0, T_1)$ and the function $f \in L^1(Y)$.

\smallskip
\noindent\emph{Step 2. Prove convergence in $L^1$.}
Fix $w\in W$, a pair $T_0,T_1$ satisfying the hypotheses, and
$f\in L^1(Y,\mu)$. Since the averages preserve constants, we may
replace $f$ by $f-\int_Y f\,d\mu$ and assume that $\int_Y f\,d\mu=0$.

Write $P_0(v)=\mathrm{id}_Y$ and $P_j(v)=T_{v_j}\cdots T_{v_1}$ for $j\ge1$.
Fix $H\ge1$. We compare $A_N^w f$ with the mean of $N$ sliding
averages, each taken over $H$ consecutive terms.
Since $P_\ell(\sigma^jw)\circ P_j(w)=P_{j+\ell}(w)$, the average
over the block starting at time $j+1$ is
\[
 (A_H^{\sigma^jw} f)\circ P_j(w)
 =\frac1H\sum_{\ell=1}^H f\circ P_{j+\ell}(w).
\]
Averaging over $j$ and interchanging the two sums gives
\[
 \frac1N\sum_{j=0}^{N-1}(A_H^{\sigma^jw} f)\circ P_j(w)
 =\frac1H\sum_{\ell=1}^H
   \left(\frac1N\sum_{j=0}^{N-1}f\circ P_{j+\ell}(w)\right).
\]

For $1\le\ell\le H$ and $N\ge H$, the inner average runs from
time $\ell$ to time $N+\ell-1$. Subtracting $A_N^w f$ cancels
the terms at times $\ell,\ldots,N$, leaving
\begin{align*}
 \frac1N\sum_{j=0}^{N-1}f\circ P_{j+\ell}(w)-A_N^w f
 =\frac1N\sum_{n=N+1}^{N+\ell-1}f\circ P_n(w)
          -\frac1N\sum_{n=1}^{\ell-1}f\circ P_n(w).
\end{align*}
Each sum on the right contains $\ell-1$ terms. Since $P_n(w)$
preserves $\mu$, we have $\|f\circ P_n(w)\|_1=\|f\|_1$. Thus
\[
 \left\|\frac1N\sum_{j=0}^{N-1}f\circ P_{j+\ell}(w)-A_N^w f\right\|_1
 \le \frac{2(\ell-1)}{N}\|f\|_1.
\]
Averaging these differences over $\ell$ and applying the triangle
inequality, we obtain
\begin{align*}
 &\left\|\frac1N\sum_{j=0}^{N-1}(A_H^{\sigma^jw} f)\circ P_j(w)
              -A_N^w f\right\|_1\\
 &\qquad\le \frac{2\|f\|_1}{NH}\sum_{\ell=1}^H(\ell-1)
 =\frac{H-1}{N}\|f\|_1.
\end{align*}
Applying the triangle inequality once more and using the fact that
each $P_j(w)$ preserves $\mu$, we conclude that
\begin{equation}\label{eq:sliding-average-bound}
 \begin{aligned}
 \|A_N^w f\|_1
 &\le \frac1N\sum_{j=0}^{N-1}
      \|(A_H^{\sigma^jw}f)\circ P_j(w)\|_1
      +\frac{H-1}{N}\|f\|_1\\
 &=\frac1N\sum_{j=0}^{N-1}\|A_H^{\sigma^jw}f\|_1
      +\frac{H-1}{N}\|f\|_1.
 \end{aligned}
\end{equation}
To evaluate the last average, let $\mathcal L_H(X)$ be the set of
length-$H$ prefixes of words in $X$. For each $u\in\mathcal L_H(X)$,
choose $v_u\in[u]$. If $v\in[u]$, then $v$ and $v_u$ agree in
their first $H$ letters. Hence $P_n(v)=P_n(v_u)$ for $1\le n\le H$,
and consequently
$A_H^v f=A_H^{v_u}f$.
Thus $v \mapsto \|A_H^v f\|_1$ is constant on $[u]$. Since every $v\in X$
belongs to exactly one of these finitely many cylinders, we have
\[
 \|A_H^v f\|_1
 =\sum_{u\in\mathcal L_H(X)}\|A_H^{v_u}f\|_1\,\one_{[u]}(v).
\]
Applying \eqref{eq:cylinder-frequencies} to this finite linear
combination of cylinder indicators gives, for every $w\in W_1$,
\begin{align*}
 \lim_{N\to\infty}\frac1N\sum_{j=0}^{N-1}\|A_H^{\sigma^jw}f\|_1
 &=\sum_{u\in\mathcal L_H(X)}\|A_H^{v_u}f\|_1\,\nu([u])\\
 &=\int_X\|A_H^v f\|_1\,d\nu(v).
\end{align*}
For fixed $H$, the boundary term $(H-1)\|f\|_1/N$ tends to zero.
Taking the limit superior in \eqref{eq:sliding-average-bound} therefore gives
\begin{equation}\label{eq:skew-product-bound}
 \limsup_{N\to\infty}\|A_N^w f\|_1
 \le \int_X\|A_H^vf\|_1\,d\nu(v).
\end{equation}
To estimate the integral on the right, define
$F:X\times Y\to\C$ by $F(v,y)=f(y)$.
Since
\[
 S^n(v,y)=(\sigma^nv,P_n(v)y),
\]
we have
\[
 \frac1H\sum_{n=1}^H F\circ S^n(v,y)
 =\frac1H\sum_{n=1}^H f(P_n(v)y)
 =A_H^vf(y).
\]
Hence, by Fubini's theorem,
\begin{align*}
 \int_X\|A_H^vf\|_1\,d\nu(v)
 &=\int_X\int_Y|A_H^vf(y)|\,d\mu(y)\,d\nu(v)\\
 &=\left\|\frac1H\sum_{n=1}^H F\circ S^n
   \right\|_{L^1(\nu\times\mu)}.
\end{align*}
Since $S$ is ergodic and
\[
 \int_{X\times Y}F\,d(\nu\times\mu)
 =\int_Y f\,d\mu=0,
\]
the $L^1$ mean ergodic theorem gives
\[
 \lim_{H\to\infty}
 \left\|\frac1H\sum_{n=1}^H F\circ S^n
 \right\|_{L^1(\nu\times\mu)}=0.
\]
Letting $H\to\infty$ in \eqref{eq:skew-product-bound}, we obtain
\[
 \limsup_{N\to\infty}\|A_N^w f\|_1
 \le \lim_{H\to\infty}
 \int_X\|A_H^vf\|_1\,d\nu(v)=0.
\]
Thus $A_N^w f\to0$ in $L^1(Y,\mu)$.

\smallskip
\noindent\emph{Step 3. Identify the pointwise limit.}
Since $w\in W_0$, $w$ is $L^1$-good. Hence the averages $A_N^w f$ converge $\mu$-almost
everywhere. By Step~2 they converge in measure to zero, so their
almost-everywhere limit is zero. Adding back the mean gives the
claimed convergence for every $f\in L^1(Y,\mu)$.
\end{proof}

\section{Pointwise ergodic theorems for primitive binary substitutions}
\label{sec:primitive-binary-substitutions}

Once balance is known, Corollary~\ref{thm:balanced-word-residue-weights}
reduces Theorem~\ref{thm:primitive-binary-substitution-pet} to proving
that the residue indicators in \eqref{eq:word-residue-indicators} are universal pointwise $L^1$ good weights.
We establish this property in two ways, depending on whether the
second eigenvalue $\theta$ vanishes.

\subsection{Weyl almost periodicity of residue indicators}
\label{subsec:weyl-residue-indicators}

For $0<|\theta|<1$, we use the pure discrete spectrum of the
substitution shift to prove that the residue indicators are Weyl
almost periodic.

A bounded sequence $u=(u(n))_{n\ge1}$ is \emph{Weyl almost periodic}
if for every $\varepsilon>0$ there is a finite exponential sum
$P(n)=\sum_{j=1}^J c_j e^{2\pi i n\beta_j}$, with $\beta_j\in\R$, such that
\[
 \limsup_{N\to\infty}\sup_{k\in\N_0}
 \frac1N\sum_{n=1}^N |u(k+n)-P(k+n)|<\varepsilon.
\]
Requiring this estimate only for $k=0$ gives the definition of
\emph{Besicovitch almost periodicity}. 
By a theorem of Ryll-Nardzewski~\cite{RyllNardzewski1975}
(see also \cite[Theorem~B.4(2), p.~68]{CLT2004}),
every bounded Besicovitch almost periodic sequence is a
universal pointwise $L^1$ good weight.

\begin{lemma}\label{lem:pure-discrete-residue-weights}
Let $w$ be a one-sided fixed word of a primitive substitution $\sigma$
on a finite alphabet $\mathcal A$. Suppose that the two-sided
substitution subshift $(X_\sigma,S)$ has pure discrete spectrum 
with respect to its unique invariant probability measure.
For $F:\mathcal A\to\Z$, put $s_n(F)=\sum_{j=1}^n F(w_j)$.
If $s_n(F)-n\alpha$ is bounded for some $\alpha\in\R$, then for every
integer $M\ge1$ the residue indicators
\[
 \bigl(\one_{\{r\}}(s_n(F)\bmod M)\bigr)_{n\ge1},\qquad r\in\Z/M\Z,
\]
are Weyl almost periodic. In particular, they are universal pointwise
$L^1$ good weights.
\end{lemma}

\begin{proof}

Here $X_\sigma$ consists of all two-sided words whose finite factors
occur in $w$, and $S$ denotes the left shift.
Primitivity makes $(X_\sigma,S)$ minimal and uniquely ergodic.
Choose $x\in X_\sigma$ with $x_j=w_j$ for all $j\ge1$.
Indeed, uniform recurrence gives occurrences of every prefix of $w$
arbitrarily far to the right. Aligning successively longer prefixes
at coordinate one and taking a subsequential limit gives $x$.

The function $\phi(y)=F(y_1)-\alpha$ is continuous because
it depends only on the coordinate $y_1$. 
Since $x_j=w_j$ for $j\ge1$, we have
\[
 \sum_{j=0}^{n-1}\phi(S^jx)
 =\sum_{j=1}^n\bigl(F(w_j)-\alpha\bigr)=s_n(F)-n\alpha.
\]
Since $S$ is a minimal homeomorphism
 and these sums
are bounded, the Gottschalk--Hedlund theorem
\cite[Theorem~14.11]{GottschalkHedlund1955}
(see also \cite{Jiang2023,KatokHasselblatt1995})
gives a continuous $H:X_\sigma\to\R$
 with $\phi=H\circ S-H$. Hence
\[
 s_n(F)=n\alpha+H(S^nx)-H(x).
\]
For $t\in\R$, write $e(t)=\exp(2\pi i t)$ and $\chi_h(t)=e(ht/M)$. 
As $h$ runs from $0$ to $M-1$, the restrictions of $\chi_h$ to $\Z$
induce all the characters of $\Z/M\Z$. By finite Fourier inversion,
\begin{align}\label{Fourier-inversion}
   \one_{\{r\}}(s_n(F)\bmod M)
 =\frac1M\sum_{h=0}^{M-1}\overline{\chi_h(r)}\,\chi_h(s_n(F)).
\end{align}
Fix $h$ and put $G=\chi_h\circ H$.
Then
\begin{equation}\label{eq:residue-phase-factorization}
 \chi_h(s_n(F))=\overline{G(x)}\,e(nh\alpha/M)\,G(S^nx).
\end{equation}

Every 
$L^2$ eigenfunction of the shift has a continuous representative.
For aperiodic substitutions this follows from Host's theorem in its
two-sided form (see Appendix~\ref{app:substitution-spectrum}).
For periodic $w$ the subshift is finite.
We prove directly that $(G(S^nx))_{n\ge1}$ is Weyl almost periodic,
following the argument of Lenz, Spindeler and Strungaru
\cite[proof of Theorem~5.5]{LSS2024}.
Let $\mu$ be the unique invariant probability measure on $X_\sigma$.
Since the shift has pure discrete spectrum, the continuous
representatives of its eigenfunctions span a dense subspace of 
$L^2(X_\sigma,\mu)$. Given $\varepsilon>0$, choose
a finite linear combination $Q$ of these eigenfunctions such that
\[
\int_{X_\sigma}|G-Q|\,d\mu
 \le \|G-Q\|_{L^2(\mu)}<\varepsilon.
\]
By minimality, $\mu$ has full support. Thus for each continuous
eigenfunction $\psi$ with eigenvalue $e(\beta)$, the identity
$\psi\circ S=e(\beta)\psi$ holds everywhere.
In particular, $\psi(S^nx)=\psi(x)e(n\beta)$, so $P(n)=Q(S^nx)$ is a finite
exponential sum.

The uniform ergodic theorem~\cite[Theorem~6.19]{Walters1982}
applied to the continuous function $|G-Q|$ gives convergence
uniformly in the starting point, in particular over all $S^kx$
with $k\ge0$. Hence
\[
 \lim_{N\to\infty}\sup_{k\in\N_0}
 \frac1N\sum_{n=1}^N |G(S^{k+n}x)-P(k+n)|
 =\int_{X_\sigma}|G-Q|\,d\mu<\varepsilon.
\]
This proves the claimed Weyl almost periodicity of $(G(S^nx))_{n\ge1}$.

Multiplication by the exponential $e(nh\alpha/M)$ and the constant
$\overline{G(x)}$ preserves Weyl almost periodicity. Thus
\eqref{eq:residue-phase-factorization} gives this property for each
sequence $(\chi_h(s_n(F)))_{n\ge1}$, and Fourier inversion
\eqref{Fourier-inversion} gives it for the residue indicator.
Weyl almost periodicity implies Besicovitch almost
periodicity, so \cite[Theorem~B.4(2)]{CLT2004} yields the good-weight
assertion.
\end{proof}

\subsection{Uniformly recurrent automatic sequences as good weights}
\label{subsec:automatic-good-weights}

When $\theta=0$, we show in Section~\ref{subsec:substitution-proof}
that each residue indicator is automatic and uniformly recurrent.
Recall that a sequence $(a(k))_{k\ge1}$ is $q$-automatic if a finite
automaton with output produces $a(k)$ from the base-$q$ digits of
$k-1$, read from most to least significant. We call the sequence
automatic if this holds for some integer $q\ge2$, and uniformly
recurrent if every finite factor of the sequence occurs infinitely often with bounded gaps.

\begin{lemma}\label{lem:uniformly-recurrent-automatic-weights}
Every uniformly recurrent complex-valued automatic sequence is a
universal pointwise $L^1$ good weight.
\end{lemma}

\begin{proof}
Write the given sequence as $(a(k))_{k\ge1}$. Since $a$ is automatic and uniformly recurrent,
Cobham's theorem~\cite[Theorem~5]{Cobham1972} gives a primitive
substitution $\sigma$ of constant length $q\ge2$ on a finite
alphabet $\mathcal A$, a fixed point
$x=(x_k)_{k\ge1}$ of $\sigma$, and a coding
$\tau:\mathcal A\to\C$ such that
\[
 a(k)=\tau(x_k)\qquad(k\ge1).
\]
The automaton starts at $x_1$. On reading a digit $d$ in state $c$,
it moves to the letter at position $d+1$ in $\sigma(c)$.
Since $x=\sigma(x)$, we have
\[
 x_{q(k-1)+d+1}=(\sigma(x_k))_{d+1}
 \qquad(k\ge1,\ 0\le d<q).
\]
Thus reading the base-$q$ digits of $k-1$ from most to least
significant leads to $x_k$, with output $a(k)$.
Primitivity makes the automaton strongly connected. Since $\sigma(x_1)$
begins with $x_1$, the digit zero leaves the initial state unchanged.

We can therefore apply the decomposition theorem of Byszewski,
Konieczny and M\"ullner~\cite[Theorems~B and~4.1]{BKM2023} in the
form given in Appendix~\ref{app:automatic-decomposition}. We obtain
$a=b+v$ with $b$ and $v$ of finite range.
Moreover, for every $\varepsilon>0$, there exists a periodic
sequence $P$ such that
\[
 \limsup_{N\to\infty}\frac1N\sum_{k=1}^N|b(k)-P(k)|<\varepsilon.
\]
The remaining component $v$ satisfies
\begin{equation}\label{eq:automatic-u2-decay}
 \|v\|_{U^2[N]}\ll N^{-c}
\end{equation}
for some $c>0$, where $[N]=\{1,\ldots,N\}$.
We use the normalization of the Gowers $U^2$-norm in
\eqref{eq:gowers-u2}.

We finally prove pointwise convergence for both components.
Let $R$ be a measure-preserving transformation of a probability space
$(Y,\nu)$ and $g\in L^1(Y)$.
Every periodic sequence is a finite exponential
sum. Thus $b$ is bounded and Besicovitch almost periodic, so
\cite[Theorem~B.4(2)]{CLT2004} gives almost-everywhere convergence
of $N^{-1}\sum_{k=1}^N b(k)g(R^ky)$.

For the term weighted by $v$, we use two properties of the Gowers
norms on intervals~\cite[\S2.2, pp.~7--8]{BKM2023}. For every
$f:[N]\to\C$,
\[
\left|\frac1N\sum_{k=1}^N f(k)\right|
 \ll\|f\|_{U^2[N]}.
\]
Indeed, put $c_s=\sum_{j,k\in[N],\,j+k=s} f(j)f(k)$ for $2\le s\le2N$.
By Cauchy--Schwarz and \eqref{eq:gowers-u2},
\[
 \left|\sum_{k=1}^N f(k)\right|^4
 =\left|\sum_{s=2}^{2N}c_s\right|^2
 \le (2N-1)\sum_{s=2}^{2N}|c_s|^2
 =(2N-1)\#\mathcal P_N\,\|f\|_{U^2[N]}^4.
\]
The estimate follows since $\#\mathcal P_N\le N^3$.
Multiplication by a linear phase preserves the $U^2[N]$-norm.
Indeed, for $(j,k,\ell,m)\in\mathcal P_N$, replacing
$f(n)$ by $f(n)e^{2\pi i n\beta}$ introduces the factor
\[
 e^{2\pi i\beta(j+k-\ell-m)}=1
\]
in the corresponding summand of \eqref{eq:gowers-u2}, since $j+k=\ell+m$.
Applying the mean estimate to $f(k)=v(k)e^{2\pi i k\beta}$ and
using \eqref{eq:automatic-u2-decay}, we obtain
\[
 \sup_{\beta\in\R}\left|\frac1N\sum_{k=1}^N v(k)e^{2\pi i k\beta}\right|
 \ll \|v\|_{U^2[N]}\ll N^{-c}.
\]
Since $N^{-c}=O((\log N)^{-2})$, this verifies
\eqref{eq:fan-fourier-bound} with $H=2$. By Fan's
criterion~\cite[Corollary~1]{Fan2019} (see also the linear case of
Eisner and Konieczny~\cite[Proposition~3.2]{EisnerKonieczny2018}),
we obtain
\[
\frac1N\sum_{k=1}^N v(k)g(R^ky)\longrightarrow0
 \qquad\text{for $\nu$-almost every }y.
\]
Since $a=b+v$, the two preceding conclusions imply that
\[
\frac1N\sum_{k=1}^N a(k)g(R^ky)
\]
converges for $\nu$-almost every $y$. Thus $a$ is a universal
pointwise $L^1$ good weight.
\end{proof}

\subsection{Proof of Theorem~\ref*{thm:primitive-binary-substitution-pet}}
\label{subsec:substitution-proof}

Let $w$ be any one-sided fixed word of $\sigma$.
Write $A$ for the incidence matrix of $\sigma$ and $\alpha$ for the frequency
of ones in $w$. By Adamczewski's balance theorem
\cite[Theorem~13(i)]{Adamczewski2003}, $w$ is $C$-balanced for some
positive integer $C$. The proof of Proposition~7 in the same paper
gives, with the same constant $C$,
\[
 |s_n-n\alpha|\le C\qquad(n\ge1).
\]
Set $M=2C+1$. By Corollary~\ref{thm:balanced-word-residue-weights},
to prove that $w$ is $L^1$-good, it suffices to show that for every
$r\in\Z/M\Z$, the sequence
\[
 \bigl(\one_{\{r\}}(s_n\bmod M)\bigr)_{n\ge1}
\]
is a universal pointwise $L^1$ good weight.

\smallskip
\textbf{Case $0<|\theta|<1$.}
The characteristic polynomial of $A$ is a monic quadratic in $\Z[t]$.
If it were reducible over $\Q$, both roots would be integers, contrary
to $0<|\theta|<1$. Thus $\lambda>1$ is a quadratic Pisot number with
conjugate $\theta$. 
The two-symbol Pisot theorem of Hollander and
Solomyak~\cite{HollanderSolomyak2003} therefore gives pure discrete
spectrum for the two-sided substitution shift
(see Appendix~\ref{app:substitution-spectrum}).
Taking $F(a)=a$ gives $s_n(F)=s_n$, so
$|s_n(F)-n\alpha|\le C$ for every $n\ge1$.
Lemma~\ref{lem:pure-discrete-residue-weights} shows that each residue
indicator is Weyl almost periodic and hence a universal pointwise
$L^1$ good weight.

\smallskip
\textbf{Case $\theta=0$.}
To apply Lemma~\ref{lem:uniformly-recurrent-automatic-weights},
we use $\theta=0$ to prove that $(s_n\bmod M)_{n\ge1}$ is automatic.
Its uniform recurrence follows from primitivity alone.

\noindent\emph{Automaticity.}
Since the eigenvalues of $A$ are $\lambda$ and $0$, its
characteristic polynomial is
$t^2-\lambda t$. Thus $\lambda=\operatorname{tr}A$ is an integer,
and primitivity gives $\lambda>1$. By the Cayley--Hamilton theorem,
$A^2=\lambda A$. Hence the length vector
$\ell=(|\sigma(0)|,|\sigma(1)|)=(1,1)A$ satisfies
\[
 \ell A=(1,1)A^2=\lambda(1,1)A=\lambda\ell.
\]
By Dekking's length-vector criterion
\cite[\S V, Theorem~1]{Dekking1978}, in the form stated in
\cite[Theorem~2.2]{ADQ2021}, 
the identity $\ell A=\lambda\ell$ with $\lambda\ge2$ implies that
the fixed word $w$ is $\lambda$-automatic.
Since $s_n=\sum_{j=1}^n w_j$, it follows from
\cite[Corollary~6.9.3(a)]{AlloucheShallit2003} that the sequence
$(s_n\bmod M)_{n\ge1}$ is also $\lambda$-automatic.

\noindent\emph{Uniform recurrence.}
We show that $(w,0)$ is a minimal point of the finite extension
that records the residues. Let $S$ be the left shift on the
one-sided orbit closure $X_w$. Since $\sigma$ is primitive, $w$ is
uniformly recurrent, so $(X_w,S)$ is minimal.
With $S$ in place of $\sigma$, the finite extension in
\eqref{eq:residue-extension} takes the form
\[
 \widehat S(x,j)=(Sx,j+x_1\bmod M)
 \qquad\text{on }X_w\times\Z/M\Z .
\]
Since $X_w\times\Z/M\Z$ is compact and $\widehat S$ is continuous,
there is a nonempty closed $\widehat S$-invariant set $Y$ that is
minimal under inclusion among such sets. Its projection onto the
first coordinate is a nonempty closed $S$-invariant subset of $X_w$ and hence equals $X_w$.
Thus $(w,j)\in Y$ for some $j\in\Z/M\Z$.
Translation by $-j$ in the second coordinate is a homeomorphism
commuting with $\widehat S$. Replacing $Y$ by its translate,
we may therefore assume that $(w,0)\in Y$.
To each $z\in Y$ assign the sequence of second coordinates of
$\widehat S^n z$ for $n\ge1$. This map is continuous and intertwines
$\widehat S$ with the left shift, so its image is a minimal subshift.
Since
\[
 \widehat S^n(w,0)=(S^n w,s_n\bmod M)\qquad(n\ge1),
\]
this subshift contains $(s_n\bmod M)_{n\ge1}$. Thus the residue
sequence is uniformly recurrent.

For each $r\in\Z/M\Z$, the letterwise map
$j\mapsto\one_{\{r\}}(j)$ preserves both automaticity and
uniform recurrence. By Lemma~\ref{lem:uniformly-recurrent-automatic-weights},
each indicator is a universal pointwise $L^1$ good weight, as required.
\qed

\subsection{A counterexample at \texorpdfstring{$\theta=1$}{theta = 1}}
\label{subsec:substitution-boundary}

Let $w$ be the fixed word beginning with $0$ of the primitive substitution
\[
 \sigma(0)=010,\qquad \sigma(1)=011.
\]
Its incidence matrix
$\bigl(\begin{smallmatrix}2&1\\1&2\end{smallmatrix}\bigr)$
has eigenvalues $3$ and $1$.

On $\T=\R/\Z$ with normalized Lebesgue measure $\m$, take the commuting
maps $T_0x=2x$ and $T_1x=3x$ modulo $1$.
By Fan, Fan and Li~\cite[Corollary~4.3]{FanFanLiLinfty2026},
$(2^{n-s_n}3^{s_n})_{n\ge1}$ is not $L^\infty$-Khinchin.
It follows that
for some $f\in L^\infty(\T)$ the averages diverge on a set of positive
measure. In particular, $w$ is not $L^1$-good.

This fixed word has unbounded balance. Indeed, the proof of the cited
corollary gives $n-2s_n$ as the number of digits equal to $1$ in the
ternary expansion of $n$. For $m=(3^r-1)/2$, the ternary expansions of
$m$ and $2m$ consist of $r$ ones and $r$ twos, respectively. Thus the
first two consecutive blocks of length $m$ contain $(m-r)/2$ and
$(m+r)/2$ ones, respectively.
Their numbers of ones differ by $r$, which is arbitrarily large.
Thus the hypothesis $|\theta|<1$ in
Theorem~\ref{thm:primitive-binary-substitution-pet} cannot in general
be replaced by $|\theta|\le1$.

\appendix

\section[Background on substitutions and automatic sequences]
{Background on substitutions and automatic sequences}
\label{sec:background}

\subsection[Pure discrete spectrum and continuous eigenfunctions]
{Pure discrete spectrum and continuous eigenfunctions}
\label{app:substitution-spectrum}

Let $(X_\sigma,S,\mu)$ be the two-sided subshift of a primitive
substitution with its unique invariant probability measure.
Suppose the alphabet has two letters, the characteristic polynomial
of the incidence matrix is irreducible over $\Q$, and its Perron
eigenvalue is a quadratic Pisot number. Then the shift has pure
discrete spectrum by Hollander and Solomyak~\cite{HollanderSolomyak2003}. Thus the
eigenfunctions of $U_S f=f\circ S$ span a dense subspace of
$L^2(X_\sigma,\mu)$.

Lemma~\ref{lem:pure-discrete-residue-weights} also requires continuous
representatives of these eigenfunctions, since the orbit starts at
a prescribed point. For a primitive aperiodic substitution on any finite
alphabet, every measurable eigenvalue admits a continuous eigenfunction.
Host's original theorem~\cite[\S1.4, Theorem~(i)]{Host1986}
assumes recognizability and injectivity on letters.
Durand and Petite~\cite[\S\S2.5--2.6]{DurandPetite2023}
explain why recognizability suffices in the two-sided setting and
why the conclusion holds for every primitive aperiodic substitution
subshift. See also Moss\'e~\cite[Theorems~1 and~2]{Mosse1996}
on recognizability.
Ergodicity makes each eigenspace one-dimensional, so every $L^2$
eigenfunction agrees almost everywhere with a continuous one.
In the periodic case this follows directly from finiteness of $X_\sigma$.

\subsection[Decomposition of automatic sequences]
{Decomposition of automatic sequences}
\label{app:automatic-decomposition}

A sequence $b:\N\to\C$ is
\emph{rationally almost periodic} if for every $\varepsilon>0$
some periodic sequence $P:\N\to\C$ satisfies
\[
 \limsup_{N\to\infty}\frac1N
 \#\{1\le k\le N:b(k)\ne P(k)\}<\varepsilon.
\]

For $N\ge1$, write $[N]=\{1,\ldots,N\}$ and put
\[
 \mathcal P_N=\{(j,k,\ell,m)\in[N]^4:j+k=\ell+m\}.
\]
For $f:[N]\to\C$, the Gowers $U^2$-norm on $[N]$ is defined by
\begin{equation}\label{eq:gowers-u2}
 \|f\|_{U^2[N]}^4
 =\frac{1}{\#\mathcal P_N}
 \sum_{(j,k,\ell,m)\in\mathcal P_N}
 f(j)f(k)\overline{f(\ell)f(m)}.
\end{equation}
This agrees with the normalization in
\cite[\S2.2, equations~(8)--(10)]{BKM2023}.

Let $a(k)$ be the output of a finite automaton reading the base-$q$
digits of $k-1$ from most to least significant. Suppose that the
automaton is strongly connected and that reading a zero in the initial
state leaves it unchanged. Under these hypotheses, Byszewski,
Konieczny and M\"ullner~\cite[Theorems~B and~4.1]{BKM2023} give
a decomposition $a=b+v$ with $b$ rationally almost periodic and
\[
 \|v\|_{U^2[N]}\ll_a N^{-c}
 \qquad\text{for some }c>0.
\]
Their indexing starts at zero. Translating both the sequence and
the interval by one preserves the Gowers norm because
adding one to all four indices preserves the relation $j+k=\ell+m$.

By \cite[(13) and the proof of Theorem~B]{BKM2023}, $b$ is a function
of a periodic sequence and a finite-valued automatic sequence.
Thus $E=b(\N)$ is finite, and $v=a-b$ also has finite range.
Given $\varepsilon>0$, 
choose a periodic sequence $P$ for which
the upper density of $\{k:b(k)\ne P(k)\}$ is less than
$\varepsilon/(1+\operatorname{diam}(E))$.
Replacing any values of $P$ outside $E$ by
a fixed element of $E$ preserves periodicity and 
introduces no new disagreements with $b$.
Since both $b$ and the resulting $P$ take values in $E$, each
index at which they differ contributes at most $\operatorname{diam}(E)$
to the sum below. Hence
\[
 \limsup_{N\to\infty}\frac1N\sum_{k=1}^N|b(k)-P(k)|
\le \frac{\varepsilon\,\operatorname{diam}(E)}{1+\operatorname{diam}(E)}
<\varepsilon.
\]
This gives the periodic approximation used in
Lemma~\ref{lem:uniformly-recurrent-automatic-weights}.

\subsection[Fan's criterion for weighted Birkhoff averages]
{Fan's criterion for weighted Birkhoff averages}
\label{app:fan-criterion}

Let $v:\N\to\C$ be bounded. Suppose that for some $H>1/2$,
\begin{equation}\label{eq:fan-fourier-bound}
 \sup_{\beta\in\R}
 \left|\frac1N\sum_{k=1}^N v(k)e^{2\pi i k\beta}\right|
 =O\bigl((\log N)^{-H}\bigr).
\end{equation}
Then for every measure-preserving transformation $R$ of a probability
space $(Y,\nu)$ and every $g\in L^1(Y,\nu)$,
\[
 \frac1N\sum_{k=1}^N v(k)g(R^ky)\longrightarrow0
 \qquad\text{for $\nu$-almost every }y.
\]
This follows from Fan's Corollary~1~\cite{Fan2019} applied to the
weights $v(j+1)$ and the function $g\circ R$, with $j\ge0$.
The change of index multiplies the exponential sum by a factor of
modulus one. For $H=2$, one can also apply
Eisner and Konieczny~\cite[Proposition~3.2]{EisnerKonieczny2018}
with $a(j)=v(j+1)$, $p(j)=j+1$ and the function $g$.

\end{document}